\documentclass[11pt,a4paper,reqno,dvipsnames]{amsart}
\usepackage{geometry}
\usepackage{amsfonts}
\usepackage{amsmath}
\usepackage{amssymb,stmaryrd}
\usepackage{amsthm}
\usepackage{amsxtra}
\usepackage{bbm}
\usepackage{braket}
\usepackage{comment}
\usepackage{extarrows}
\usepackage{graphicx}
\usepackage{latexsym}
\usepackage{mathrsfs}
\usepackage{yhmath}

\usepackage{pdfpages}

\usepackage{mathtools}

\usepackage{float}
\usepackage{xcolor}

\usepackage{listings}
\usepackage[normalem]{ulem}

\usepackage{tikz}
\usetikzlibrary{patterns}

\usepackage[pdfborder={0 0 0}]{hyperref} 
\hypersetup{colorlinks, citecolor=blue, linkcolor=blue, urlcolor=ForestGreen}
\hypersetup{pagebackref}
\usepackage{bm}

\usepackage[initials,lite]{amsrefs} 
\AtBeginDocument{%
    \def\MR#1{}
}
\usepackage{cleveref}
\Crefname{Lemma}{Lemma}{Lemmas}
\Crefname{Theorem}{Theorem}{Theorems}
\crefname{convention}{Convention}{Conventions}
\Crefname{convention}{Convention}{Conventions}
\crefname{construction}{Construction}{Constructions}
\Crefname{construction}{Construction}{Constructions}
\crefname{subsection}{Subsection}{Subsections}
\Crefname{subsection}{Subsection}{Subsections}
\crefname{Proposition}{Proposition}{Propositions}
\Crefname{Proposition}{Proposition}{Propositions}
\crefname{Corollary}{Corollary}{Corollaries}
\Crefname{Corollary}{Corollary}{Corollaries}
\crefname{Example}{Example}{Examples}
\Crefname{Example}{Example}{Examples}
\crefname{Setting}{Setting}{Settings}
\Crefname{Setting}{Setting}{Settings}

\makeatletter
\def\cref@thmoptarg[#1]#2#3#4{%
    \ifhmode\unskip\unskip\par\fi%
    \normalfont%
    \trivlist%
    \let\thmheadnl\relax%
    \let\thm@swap\@gobble%
    \thm@notefont{\fontseries\mddefault\upshape}%
    \thm@headpunct{.}
    \thm@headsep 5\p@ plus\p@ minus\p@\relax%
    \thm@space@setup%
    #2
    \@topsep \thm@preskip               
    \@topsepadd \thm@postskip           
    \def\@tempa{#3}\ifx\@empty\@tempa%
        \def\@tempa{\@oparg{\@begintheorem{#4}{}}[]}%
    \else%
        \refstepcounter[#1]{#3}
        \@namedef{cref@#3@alias}{#1}
        \def\@tempa{\@oparg{\@begintheorem{#4}{\csname the#3\endcsname}}[]}%
    \fi%
\@tempa}%
\makeatother

\makeatother

\theoremstyle{plain}

\newtheorem{Theorem}{Theorem}[section]
\newtheorem*{Theorem*}{Theorem}
\newtheorem{Lemma}[Theorem]{Lemma}
\newtheorem{Corollary}[Theorem]{Corollary}
\newtheorem{Proposition}[Theorem]{Proposition}

\theoremstyle{definition}

\newtheorem{Assumptions and Discussion}[Theorem]{Assumptions and Discussion}

\newtheorem{Example}[Theorem]{Example}
\newtheorem{Definition}[Theorem]{Definition}

\newtheorem{Notation}[Theorem]{Notation}

\newtheorem{Setting}[Theorem]{Setting}
\theoremstyle{remark}

\newtheorem*{acknowledgment*}{Acknowledgment}

\usepackage[shortlabels]{enumitem}
\SetEnumerateShortLabel{a}{\textup{(\alph*)}}
\SetEnumerateShortLabel{A}{\textup{(\Alph*)}}
\SetEnumerateShortLabel{1}{\textup{(\arabic*)}}
\SetEnumerateShortLabel{i}{\textup{(\roman*)}}
\SetEnumerateShortLabel{I}{\textup{(\Roman*)}}
\setlist{listparindent=0.7cm}

\def\Ap{\operatorname{Ap}}

\def\dim{\operatorname{dim}}

\def\ini{\operatorname{in}} 

\def\ker{\operatorname{ker}}
\def\KK{{\mathbb K}}

\def\Mon{\operatorname{Mon}} 

\def\NN{{\mathbb N}}

\def\part{\operatorname{part}}

\def\supp{\operatorname{supp}}

\def\tail{\operatorname{tail}}

\def\ZZ{{\mathbb Z}}
\newcommand\bdzero{{\bm 0}}

\newcommand\bfa{\mathbf{a}}

\newcommand\bfb{\mathbf{b}}
\newcommand\bfc{\mathbf{c}}
\newcommand\bfd{\mathbf{d}}

\newcommand\bfe{\mathbf{e}}
\newcommand\bff{\mathbf{f}}

\newcommand\bfm{\mathbf{m}}
\newcommand\bfM{\mathbf{M}}

\newcommand\bft{\mathbf{t}}
\newcommand\bfu{\mathbf{u}}

\newcommand\bfx{\mathbf{x}}

\def\bfalpha{\mathbf{\alpha}}
\def\bfbeta{\mathbf{\beta}}

\newcommand\calA{\mathcal{A}}
\newcommand\calB{\mathcal{B}}

\newcommand\calE{\mathcal{E}}

\newcommand\calG{\mathcal{G}}

\newcommand\frakp{\mathfrak{p}}

\newcommand{\abs}[1]{{\left|#1\right|}}

\allowdisplaybreaks
\begin{document}

\title{Betti Numbers of Toric Varieties and Their Projective Closures}

\author[Kuei-Nuan Lin, Yi-Huang Shen]{Kuei-Nuan Lin and Yi-Huang Shen}



\address{Department of Mathematics, The Penn State University, McKeesport, PA,
15132, USA}
\email{linkn@psu.edu}

\address{School of Mathematical Sciences, University of Science and Technology
of China, Hefei, Anhui, 230026, P.R.~China}
\email{yhshen@ustc.edu.cn}

\begin{abstract}
        We study when the Betti numbers of an affine semigroup ring agree with those of its projective closure. By employing Gr\"{o}bner basis methods, we establish the conditions under which a 
projective toric variety of a simplicial cone is arithmetically Cohen--Macaulay, 
and prove that these conditions force the affine and projective Betti sequences 
to coincide.
    We further interpret this homological invariance in terms of Ap\'ery sets, extending results known for monomial curves to higher-dimensional semigroup rings. Finally, we give necessary and sufficient conditions for Gorensteinness. 
    
\end{abstract}

\maketitle
\section{Introduction}
Semigroup rings arising from finitely generated subsemigroups of $\mathbb{N}^n$ 
serve as fundamental algebraic models for affine and projective toric 
varieties in the sense of Sturmfels \cite[Chapter 4]{Sturmfels}. Their 
homological invariants, such as graded Betti numbers, Cohen--Macaulay and 
Gorenstein properties, and canonical module behavior, encode subtle geometric 
and combinatorial information. A central theme in this area is to understand 
how these invariants behave under natural geometric operations such as 
homogenization and taking projective closure.

Let $\Gamma \subset \mathbb{N}^n$ be a finitely generated semigroup with a generating set $\{\bfa_1,\dots,\bfa_e\}$. The associated semigroup ring $\KK[\Gamma]$ defines an affine toric variety $S(\Gamma)\subset \mathbb{A}^e$, while its homogenization $\KK[\overline{\Gamma}]$ defines the projective closure $\overline{S(\Gamma)}\subset \mathbb{P}^e$. Although these two rings are closely related, their minimal free resolutions and canonical modules may differ substantially. Understanding when the affine and projective invariants coincide is a subtle problem. 
It has been studied extensively in the case of monomial curves, yet it is far less understood in higher dimensions.

For curves, the situation is significantly simpler: the affine chart of a
projective monomial curve is always Cohen--Macaulay, and the Cohen--Macaulayness
of the projective closure can be detected by a Gr\"obner-theoretic condition on
initial ideals. In higher dimension, however, the Cohen--Macaulay property of
$S(\Gamma)$ is no longer automatic, and the behavior of Betti numbers under
homogenization becomes considerably more intricate.
The connection between Ap\'ery sets and the Cohen--Macaulay property of projective monomial curves goes back to the work of Cavaliere and Niesi \cite{CN1983}.
Such limitations call for new criteria that treat higher-dimensional toric varieties of simplicial cones uniformly.

Recent work, \cite{SahaSenguptarivastavaBetti, GGGProjectiveCM}, 
has highlighted the role of Ap\'ery sets
and their associated posets in controlling homological properties of semigroup
rings. These combinatorial structures provide a bridge between Gr\"obner bases,
Cohen--Macaulayness, and the behavior of Betti numbers. Building on these
ideas, the present paper develops a unified framework for comparing affine and
projective invariants of semigroup rings in higher dimension.

Our first main result, \Cref{CMEQ_new}, gives a Gr\"obner-theoretic
characterization of when the projective toric variety $\overline{S(\Gamma)}$
is arithmetically Cohen--Macaulay, extending the classical criterion for
monomial curves \cite[Theorem~2.2]{HerzogStamate2019CM} to higher dimension. 
This clarifies the role of extremal generators and initial ideals in determining a regular sequence on $\KK[\overline{\Gamma}]$. 
Since the case of affine varieties has already been settled in \cite[Proposition 2.1]{BERMEJO200123}, we herein concentrate on the relation between an affine variety and its projective closure.

Assuming $\overline{S(\Gamma)}$ is arithmetically Cohen--Macaulay, our second
main result, \Cref{BettiSeqSurface}, compares the Betti sequences of $\KK[\Gamma]$ and
$\KK[\overline{\Gamma}]$. We show that the graded Betti
numbers coincide under a natural Gr\"obner basis condition on non-homogeneous
binomials. This generalizes the curve case
\cite[Theorem~4.1]{SahaSenguptarivastavaBetti} and reveals how the appearance
of certain extremal variables in the support of non-homogeneous relations
governs the preservation of Betti numbers under homogenization.

\Cref{example:nonhom} illustrates that the conclusion may fail if the assumption on the support of the non-homogeneous relations is not satisfied.
In particular, we exhibit a semigroup $\Gamma$ for which both
$S(\Gamma)$ and $\overline{S(\Gamma)}$ are arithmetically Cohen--Macaulay, yet
their Betti sequences differ because a key non-homogeneous binomial fails to
involve the extremal variables. This demonstrates that the Cohen--Macaulay
assumption alone is insufficient to guarantee equality of Betti numbers.

A key point of interaction between the algebraic and combinatorial viewpoints
arises from the behavior of Ap\'ery posets under homogenization.  
Our third main result, \Cref{ApIso}, demonstrates that if \(S(\Gamma)\) is arithmetically Cohen--Macaulay, then an isomorphism between the Ap\'ery posets of \(\Gamma\) and \(\overline{\Gamma}\) forces their affine and projective Betti sequences to coincide, thereby recovering \cite[Theorem 3.1]{GGGProjectiveCM}.
This establishes a criterion for determining when homogenization preserves the minimal free resolution.
However, the converse fails in general: equality of Betti sequences does not guarantee that the corresponding Ap\'ery posets are isomorphic. \Cref{Example:NotISO} demonstrates this phenomenon explicitly, showing that Betti-number agreement alone does not capture the full combinatorial structure of the semigroup.

Finally, we extend our analysis to the Gorenstein property. Our last main
result, \Cref{thm:Gor}, provides a characterization of when the projective
closure $\overline{S(\Gamma)}$ is arithmetically Gorenstein, again in terms
of Gr\"obner bases and Ap\'ery posets. This generalizes the well-known
symmetry criterion in \cite[Proposition 5.1]{GGGProjectiveCM} for numerical
semigroups to the setting of higher-dimensional simplicial semigroups.
Moreover, we show in \Cref{ExampleGor} that the Gorenstein property
interacts delicately with homogenization: even when $S(\Gamma)$ is
Gorenstein, the projective closure may fail to be so unless the Ap\'ery
poset satisfies a precise combinatorial symmetry.

Together, these results give a comprehensive picture of how
Cohen--Macaulayness, Gorensteinness, and Betti numbers behave under
homogenization for semigroup rings of dimension at least two. They also
highlight the subtle differences between the curve case and higher-dimensional
settings, where the affine chart is no longer automatically Cohen--Macaulay and
where Gr\"obner-theoretic conditions play a decisive role.

\section{Settings}

Let $\NN$ denote the set of nonnegative integers and let $\KK$ be an algebraically closed field.
Let $e \ge n$, and let $\underline{\bfa} = \{\bfa_1=(a_{1,1},\ldots, a_{1,n}), \ldots, \bfa_e=(a_{e,1},\ldots, a_{e,n})\}$ be a sequence of \(n\)-tuples of nonnegative integers. 
This sequence generates the semigroup 
\[
    \Gamma(\underline{\bfa}) 
    \coloneqq \Set{ \sum_{j=1}^e z_j \bfa_j | z_j \in \NN }.
\]
When no confusion arises, we abbreviate $\Gamma(\underline{\bfa})$ to $\Gamma$.

Let $\eta \colon R = \KK[x_1, \ldots, x_e] \to \KK[t_1,\ldots, t_n]$ be the
\(\KK\)-algebra map defined by $\eta(x_i) = t_1^{a_{i,1}}\cdots t_n^{a_{i,n}}$
for $1 \le i \le e$. 
The ideal $\mathfrak{p}(\Gamma) \coloneqq \ker(\eta)$ depends on the chosen generating sequence $\underline{\bfa}$. It is the toric ideal of this sequence, and when the sequence is minimal, it is the defining ideal of $\Gamma$ in the usual sense. Throughout, we call $\mathfrak{p}(\Gamma)$ the defining ideal of $\Gamma$ relative to the chosen sequence, whether or not that sequence is minimal. Its zero locus is the affine toric variety
\[
    S(\Gamma)\coloneqq \{(u_1^{a_{1,1}}\cdots u_n^{a_{1,n}}, \ldots, u_1^{a_{e,1}}\cdots u_n^{a_{e,n}}) \in \mathbb{A}^e_{\KK} \mid u_1,\dots,u_n \in \KK\}.
\]
The \emph{semigroup ring} \(\KK[\Gamma]\) for the semigroup $\Gamma(\underline{\bfa})$ is
simply the coordinate ring 
\(R/\frakp(\Gamma)\).  It is known that $\mathfrak{p}(\Gamma)$ is generated by
the binomials $\bfx^{\bfc} - \bfx^{\bfd}$, where $\bfc$ and $\bfd$ are distinct
$n$-tuples of nonnegative integers with $\eta(\bfx^{\bfc}) =
\eta(\bfx^{\bfd})$.  
Notice that the support of the monomial \(\bfx^{\bfc}\), denoted by \(\supp(\bfx^{\bfc})\), is the set of variables dividing \(\bfx^{\bfc}\). We will also write \(\supp(f)\coloneqq \supp(\bfx^{\bfc})\cup\supp(\bfx^{\bfd})\), and call it the \emph{support} of $f$.

The semigroup ring $\KK[\Gamma]$ captures algebraic and combinatorial features of $\Gamma$, and its Betti numbers reflect geometric properties of the affine toric variety $S(\Gamma)$.  Generalizing the construction of projective monomial curve from affine monomial curve, throughout this paper, we consider the semigroup \(\Gamma\) satisfying the assumptions in \Cref{set:basic}. We will compare the Betti numbers of \(S(\Gamma)\) with those of the projective closure by introducing a homogenized semigroup, whose coordinate ring defines it.

The following framework will be employed throughout the remainder of this study.
\begin{Setting}
    \label{set:basic}
For a tuple $\bfa=(a_1,\dots,a_n)\in\NN^n$, write $\abs{\bfa}=\sum_{i=1}^n a_i$. We use the same notation for tuples of other lengths.
    Let \(\bfe_1=(1,0,\dots,0),\dots,\bfe_n=(0,\dots,0,1)\) be the standard basis of \(\ZZ^n\). Assume that 
    \(\bfa_{e-n+i}=\abs{\bfa_{e-n+i}}\bfe_i\)
    for \(i=1,2,\dots,n\). Therefore, \(\Gamma\) is \emph{simplicial} in the sense of \cite{RG1998}. Furthermore, assume that \(\Gamma\) is \emph{almost homogeneous} in the sense that 
    \[
        \abs{\bfa_{e-n+1}}=\cdots=\abs{\bfa_e}=\delta\coloneqq \max\{\abs{\bfa_i}\mid 1\le i\le e\}.
    \]
    Let \(\bfa_{e+1}=(a_{e+1,1},\dots,a_{e+1,n})=(0,\dots,0)\in \NN^n\) be an auxiliary tuple. Furthermore, for each \(i=1,2,\dots,e+1\), set \(\bfa_i^+\coloneqq (a_{i,1},\dots,a_{i,n},\delta-\abs{\bfa_i})\in \NN^{n+1}\). Whence, the \emph{projective semigroup} \(\overline{\Gamma(\underline{\bfa})}\), also written as \(\overline{\Gamma}\) for short, is the semigroup 
    generated by \(\bfa_1^+,\dots,\bfa_{e+1}^{+}\) in \(\NN^{n+1}\).
\end{Setting}

    Henceforth, given an integer $s$, an $s$-tuple $\mathbf{u} = (u_1, \dots, u_{s})$, and an integral vector $\mathbf{b} = (b_1, \dots, b_{s}) \in \mathbb{N}^{s}$, we adopt the multi-index notation $\mathbf{u}^{\mathbf{b}}$ to denote the monomial $u_1^{b_1} \cdots u_{s}^{b_{s}}$.

The homogenization of $\mathfrak{p}(\Gamma)$ with respect to the variable
$x_{e+1}$ is denoted by \(\mathfrak{p}(\Gamma)^h\). It defines the projective
closure 
\[
\overline{S(\Gamma)} \coloneqq \Set{[\bfu^{\bfa_1^+}:\cdots :\bfu^{\bfa_{e+1}^+}]\in \mathbb{P}^e_{\KK} | \bfu \in \KK^{n+1}\setminus \{\bdzero\}}
\]
of the variety $S(\Gamma)$ (\cite[Page 41]{EisenbudCABook}). In other words, let 
\[
    \eta^h \colon \overline{R} = \KK[x_1, \ldots,x_e, x_{e+1}] \to \KK[t_1,\ldots, t_n, t_{n+1}] 
\]
be the $\KK$-algebra map defined by
\[
\eta^h(x_i) = \bft^{\bfa_i^+}  \quad\text{for }\bft=(t_1,\dots,t_{n+1}), 1 \le i \le e+1.
\]
Then \(\mathfrak{p}(\Gamma)^h\) is precisely \(\ker(\eta^h)\).  We will also
write this prime ideal as $\overline{\mathfrak{p}(\Gamma)}$. Furthermore,
denote the coordinate ring \(\KK[x_1, \ldots,
x_{e+1}]/\overline{\mathfrak{p}(\Gamma)}\) by $\KK[\overline{\Gamma}]$. 

Since the ring $\KK[\overline{\Gamma}]$ is obtained from $\KK[\Gamma]$ by
homogenization, these two ring are inevitably closely related. However, their
homological behaviors can differ substantially. 
Let $\beta_i^R(S(\Gamma))$ be the rank of the $i$-th free module in a minimal
free resolution of the $R$-module $\KK[\Gamma]$, and
$\beta_i^{\overline{R}}(\overline{S(\Gamma)})$ be the rank of the $i$-th free
module in a minimal free resolution of the $\overline{R}$-module
$\KK[\overline{\Gamma}]$, where $R = \KK[x_1, \ldots, x_e]$ and $\overline{R} =
\KK[ x_1, \ldots, x_{e+1}]$.  They are the $i$-th Betti numbers of the variety $S(\Gamma)$ and its projective closure $\overline{S(\Gamma)}$
respectively.  A central question of this paper is to determine when
$\KK[\Gamma]$ and $\KK[\overline{\Gamma}]$ share the same Betti
numbers.

\section{Betti Sequences}

We first establish a Gr\"obner-theoretic equivalence that characterizes when a projective toric variety is arithmetically Cohen–Macaulay. While references \cite{BermejoGimenez2000} and \cite[Proposition 2.1]{BERMEJO200123} settle the affine case, our work focuses on the relation between an affine variety and its projective closure, and lays the groundwork for comparing affine and projective invariants. This further extends the curve case in \cite[Theorem~2.2]{HerzogStamate2019CM} to arbitrary higher-dimensional varieties. As customary, for a monomial ideal \(I\), we denote by \(G(I)\) its minimal monomial generating set.

\begin{Proposition}\label{CMEQ_new}
     Let \(<\) denote any degree reverse lexicographic order on the ring \(R=\KK[x_1,\ldots,x_e]\) in which \(x_{e-(n-1)}>\cdots>x_e\) are the smallest variables. Let \(<_+\) be the induced degree reverse lexicographic order on \(\overline{R}=R[x_{e+1}]\) such that \(x_e > x_{e+1}\).
    The following conditions are equivalent:
    \begin{enumerate}[a]
        \item \label{CMEQ_new_a} the projective toric variety
            $\overline{S(\Gamma)}$ is arithmetically Cohen--Macaulay;
        \item \label{CMEQ_new_b}the ideal $\operatorname{in}_{<_+}(\overline{\mathfrak{p}(\Gamma)})$ is Cohen--Macaulay;
        \item \label{CMEQ_new_c} the ideal $\operatorname{in}_{<}(\mathfrak{p}(\Gamma))$ is Cohen--Macaulay;
        \item \label{CMEQ_new_d} no variable in $\{x_{e-(n-1)},\ldots, x_e\}$ divides any element of $G(\operatorname{in}_{<}(\mathfrak{p}(\Gamma)))$;
        \item \label{CMEQ_new_e} no variable in $\{x_{e-(n-1)},\ldots,x_e, x_{e+1}\}$ divides any element of $G(\operatorname{in}_{<_+}(\overline{\mathfrak{p}(\Gamma)}))$;
        \item \label{CMEQ_new_f} no variable in $\{x_{e-(n-1)},\ldots, x_e\}$ divides any element of $G(\operatorname{in}_{<_+}(\overline{\mathfrak{p}(\Gamma)}))$.
    \end{enumerate}
    Moreover, if  $S(\Gamma)$ is arithmetically Cohen--Macaulay, then the above conditions are also equivalent to 
    \begin{enumerate}[a,resume]
        \item \label{CMEQ_new_g} $\operatorname{in}_{<}(x_{e-(n-1)},\dots,x_e, \mathfrak{p}(\Gamma)) = (x_{e-(n-1)},\dots,x_e, \operatorname{in}_{<}(\mathfrak{p}(\Gamma)))$.
    \end{enumerate}
\end{Proposition}
    
\begin{proof}
    We first compare the relevant initial ideals.  By
    \cite[Lemma~2.1]{HerzogStamate2019CM}, the sets of minimal monomial
    generators of the initial ideals coincide:
    \[
        G\!\left(\operatorname{in}_{<}(\mathfrak{p}(\Gamma))\right)
        =
        G\!\left(\operatorname{in}_{<_{+}}(\overline{\mathfrak{p}(\Gamma)})\right).
    \]
    Since the conditions in \ref{CMEQ_new_b}, \ref{CMEQ_new_c},
    \ref{CMEQ_new_d}, \ref{CMEQ_new_e}, and \ref{CMEQ_new_f} are expressed in
    terms of these initial ideals and their generators, this equality yields
    \[
        \ref{CMEQ_new_b}\Longleftrightarrow \ref{CMEQ_new_c},
        \qquad
        \ref{CMEQ_new_d}\Longleftrightarrow \ref{CMEQ_new_f}\Longleftrightarrow \ref{CMEQ_new_e}.
    \]

    If \ref{CMEQ_new_e} holds, then the variables
    \(x_{e-(n-1)},\ldots,x_e,x_{e+1}\) form a regular sequence on
    \(R[x_{e+1}]/\operatorname{in}_{<_{+}}(\overline{\mathfrak{p}(\Gamma)})\).
    Since
    \[
        \dim(R[x_{e+1}]/\operatorname{in}_{<_{+}}(\overline{\mathfrak{p}(\Gamma)})) = \dim(R[x_{e+1}]/\overline{\mathfrak{p}(\Gamma)})=n+1,
    \]
    \ref{CMEQ_new_b} follows.

    In addition, the implication \ref{CMEQ_new_b} $\Rightarrow$
    \ref{CMEQ_new_a} is a standard consequence of depth comparison between an
    ideal and its initial ideal (see \cite[Corollary~3.3.5]{HHMon}).

    Now, we assume \ref{CMEQ_new_a}. The semigroup ring
    $\KK[\overline{\Gamma}]$ is Cohen--Macaulay precisely when
    \[
        t_{e-(n-1)}^{\delta},\ldots,t_e^{\delta},t_{e+1}^{\delta}
    \]
    forms a regular sequence on it (see \cite[Lemma~2.4]{GotoSuzukiWatanabe}).
    Via the standard presentation of $\KK[\overline{\Gamma}]$, this is
    equivalent to the sequence
    \[
        x_{e-(n-1)},\ldots,x_e,x_{e+1}
    \]
    being regular on $R[x_{e+1}]/\overline{\mathfrak{p}(\Gamma)}$.  A theorem
    of Bayer and Stillman (see \cite[Theorem~15.13]{EisenbudCABook}) then
    transfers this regularity to the initial ideal, yielding \ref{CMEQ_new_e}.
    Thus all stated conditions from \ref{CMEQ_new_a} to \ref{CMEQ_new_f}  are
    equivalent.

    Finally, suppose that $S(\Gamma)$ is arithmetically Cohen--Macaulay, or
    equivalently that $\frakp(\Gamma)$ is Cohen--Macaulay. In this case,
    \cite[Lemma~2.4]{GotoSuzukiWatanabe} shows that
    $x_{e-(n-1)},\ldots,x_e$ is a regular sequence modulo $\frakp(\Gamma)$.
    Therefore, the equivalence between \ref{CMEQ_new_d} and
    \ref{CMEQ_new_g} follows from \cite[Corollary~2.7]{CimpoeasStamate}.
\end{proof}

A direct consequence of this Gr\"obner-theoretic characterization is that
Cohen--Macaulayness descends from the projective setting to the affine setting.
\begin{Corollary}
    \label{cor:projCM_implies_localCM}
    If \(\overline{S(\Gamma)}\) is arithmetically Cohen--Macaulay, then
    \(S(\Gamma)\) is also arithmetically Cohen--Macaulay.
\end{Corollary}
\begin{proof}
    If \(\overline{S(\Gamma)}\) is arithmetically Cohen--Macaulay, then the
    ideal \(\operatorname{in}_{<}(\mathfrak{p}(\Gamma))\) is Cohen--Macaulay.
    Consequently, the ideal \(\mathfrak{p}(\Gamma)\) is also Cohen--Macaulay.
\end{proof}

We now leverage the Cohen--Macaulay criterion to compare affine and projective
Betti numbers. Under a mild hypothesis on the reduced Gr\"obner basis,
homogenization preserves Betti numbers, generalizing
\cite[Theorem~4.1]{SahaSenguptarivastavaBetti}.

\begin{Theorem}
    \label{BettiSeqSurface}
    Suppose that $\overline{S(\Gamma)}$ is arithmetically Cohen--Macaulay. Let
    $\calG$ be a reduced Gr\"obner basis of $\mathfrak{p}(\Gamma)$, with
    respect to the degree reverse lexicographic order such that $x_i
    >x_{e-(n-1)}>\cdots> x_e$ for all \(i=1,\dots,e-n\). If for every
    non-homogeneous element $g$ of $\calG$, one of $x_{e-(n-1)},\dots,x_e$ must
    exist in the support of $g$, then    
    \[
        \beta_i^R(S(\Gamma)) = \beta_i^{\overline{R}}(\overline{S(\Gamma)})
    \]
    for all \(i\).
\end{Theorem}
\begin{proof}
    It follows from \cite[Lemma 2.1]{HerzogStamate2019CM} that
    $\calG^h\coloneqq \{g^h\mid g\in \calG\}$ is a Gr\"obner basis of
    $\overline{\mathfrak{p}(\Gamma)}$, with respect to the monomial order
    \(<_+\) induced by $x_{e+1}$. If $g\in \calG$ is homogeneous, then $g^h=h$.
    If the binomial $g$ is not homogeneous, then some $x_i\in
    \{x_{e-(n-1)},\dots,x_e\}$ exists in the support of $g$. Since
    $\overline{S(\Gamma)}$ is arithmetically Cohen--Macaulay, it follows from
    \Cref{CMEQ_new} that $x_i$ does not divide the leading monomial of $g$,
    i.e., $x_i$ divides the tailing monomial of the binomial $g$. In summary,
    we have $(\calG^h, x_{e-(n-1)}, \dots,x_e,x_{e+1})=
    (\calG,x_{e-(n-1)},\dots,x_e,x_{e+1})$.

    Since $\overline{S(\Gamma)}$ is arithmetically Cohen--Macaulay,
    \(x_{e+1},x_e,\ldots, x_{e-(n-1)}\) is a regular sequence on
    $\overline{R}/\ini_{<_+}(\calG^h)$ by
    \Cref{CMEQ_new}.  Therefore,  \(x_{e+1},x_e,\ldots, x_{e-(n-1)}\) is a
    regular sequence on
    $\KK[\overline{\Gamma}]=\overline{R}/(\calG^h)$ by
    \cite[Theorem 15.13]{EisenbudCABook}.  Likewise, \(x_e,\ldots,x
    _{e-(n-1)}\) is a regular sequence on
    $\KK[\Gamma]=R/(\calG)$.
    Now, it follows from \cite[Corollary 20.4(1)]{Peeva} that
    \begin{align*}
        \beta_i^{\overline{R}}(\overline{S(\Gamma)})&=
        \beta_i^{\overline{R}}\!\left( \overline{R}/(\calG^h) \right)\\
        &= \beta_i^{\overline{R}/(x_{e-(n-1)},\ldots,x_e,x_{e+1})}\! \left( \overline{R}/(\calG^h, x_{e-(n-1)},\ldots, x_e, x_{e+1}) \right) \\ 
        &= \beta_i^{\overline{R}/(x_{e-(n-1)},\ldots,x_e,x_{e+1})}\!\left( \overline{R}/(\calG, x_{e-(n-1)},\ldots, x_e, x_{e+1}) \right) \\ 
        &= \beta_i^{R/(x_{e-(n-1)},\ldots, x_e)}\!\left( R/(\calG, x_{e-(n-1)},\ldots,x_e) \right) \\
        &= \beta_i^{R}\!\left( R/(\calG) \right)=\beta_i^R(S(\Gamma)). \qedhere
    \end{align*}
\end{proof}

The following example shows that the hypothesis on the support of non-homogeneous Gr\"obner basis elements in \Cref{BettiSeqSurface} is necessary, even under Cohen--Macaulay conditions.

\begin{Example}\label{example:nonhom}
    Let $\Gamma$ be the semigroup generated by 
    $\bfa_1 = (3,2)$, $\bfa_2 = (1,4)$, $\bfa_3 = (2,2)$, 
    $\bfa_4 = (4,2)$, $\bfa_5 = (3,3)$, $\bfa_6 = (0,7)$, 
    and $\bfa_7 = (7,0)$. 
    The binomial $x_3^3 - x_5^2$ appears in the reduced Gr\"obner basis 
    of $\mathfrak{p}(\Gamma)$, and its support contains neither $x_6$ nor $x_7$. 
    The Betti sequence of $\overline{S(\Gamma)}$ is $(1,12,40,57,39,11)$, 
    while the Betti sequence of $S(\Gamma)$ is $(1,11,36,53,36,9)$, 
    even though both rings are arithmetically Cohen--Macaulay.
\end{Example}

To explain this discrepancy, 
we recall Ap\'ery sets \cite{RG1998} and their associated posets. These capture the combinatorics behind the Gr\"obner-theoretic conditions above.

\begin{Notation} 
    Let \(\underline{\bfa}= \{\mathbf{a}_1, \dots, \mathbf{a}_e\}\) be the
    generating set of \(\Gamma\), as defined earlier in \Cref{set:basic}. Set
    \(\mathbf{a}_{e+1} = (0, \dots, 0) \in \mathbb{N}^n\).
    \begin{enumerate}[a]
        \item Recall that for each \(\mathbf{a}_i = (a_{i,1}, \dots, a_{i,n})\), we set \(\mathbf{a}_i^+ \coloneqq (a_{i,1}, \dots, a_{i,n}, \delta - |\mathbf{a}_i|)\).
        \item For each tuple \(\mathbf{b} = (b_1, \dots, b_n, b_{n+1}) \in \mathbb{N}^{n+1}\), we define \(\mathbf{b}^- \coloneqq (b_1, \dots, b_n) \in \mathbb{N}^n\).
        \item Let \(E \coloneqq \{\mathbf{a}_{e-(n-1)}, \dots, \mathbf{a}_e\}\) and \(\overline{E} \coloneqq \{\mathbf{a}_{e-(n-1)}^+, \dots, \mathbf{a}_e^+, \mathbf{a}_{e+1}^+\}\), which denote the sets of extremal generators of the simplicial semigroups \(\Gamma\) and \(\overline{\Gamma}\), respectively.
    \end{enumerate}
\end{Notation}

The notation above separates affine and projective data in a way compatible with homogenization: passing from $\bfa_i$ to $\bfa_i^+$ records the additional homogeneous degree, while $(\cdot)^+$ and $(\cdot)^-$ allow us to move between the two settings.
This correspondence enables a comparison of $\KK[\Gamma]$ and $\KK[\overline{\Gamma}]$ via Ap\'ery sets with respect to $E$ and $\overline{E}$, which encode the variables appearing in the Gr\"obner-theoretic Cohen--Macaulay criteria.

\begin{Definition}
    Let  \(\Gamma\) be a semigroup.  The \emph{Ap\'ery set} of a finite subset $\mathcal{B}$ of $\Gamma$ is defined as
    \[
        \operatorname{Ap}(\Gamma,\mathcal{B}) \coloneqq 
        \{ \bfc \in \Gamma \mid \bfc - \bfb \notin \Gamma \text{ for all } \bfb \in \mathcal{B} \}.
    \]
    When \(\mathbf{0}\notin \calB\), it is clear that \(\mathbf{0}\in \Ap(\Gamma,\calB)\).
   For $\mathcal{B}=E$ this is the usual Ap\'ery set of $\Gamma$.
\end{Definition}

The next lemma (a well-known criterion) characterizes the Cohen--Macaulay property of simplicial semigroup rings in terms of the Ap\'ery set with respect to the extremal generators.

\begin{Lemma}
    [{\cite[Corollary 1.6]{RG1998}}]
    \label{cor:RG1998_1_6}
    The semigroup ring  $\KK[\Gamma]$ of the simplicial semigroup \(\Gamma\) is
    Cohen--Macaulay if and only if for all $\bfc,\bfd \in \Ap(\Gamma,E)$ such
    that
    \(\bfc-\bfd \in \sum_{\bfb\in E} \mathbb{Z} \bfb\), 
    we have $\bfc=\bfd$. 
\end{Lemma}

We next compare affine and projective Ap\'ery sets.
If \(\bfc\in \overline{\Gamma}\), it is clear that \(\bfc^-\in \Gamma\).
However, in general, if \(\bfc\in \Ap(\overline{\Gamma},\overline{E})\), it
is not true that \(\bfc^-\in \Ap(\Gamma,E)\); see for instance
{\cite[Example 4]{GGGProjectiveCM}}.  Nevertheless, we have the following.

\begin{Definition}
    \label{rmk:canonical_embedding}
    For each \(\bff\in
    \Ap(\Gamma,E)\), there exists \(y\in\NN\) such that \((\bff,y)\in
    \overline{\Gamma}\).
    Let \(y\) be the smallest such that \((\bff,y)\in
    \overline{\Gamma}\).   It
    is then clear that 
    \((\bff,y)\in \Ap(\overline{\Gamma},\overline{E})\).
    The mapping
    \[
        \mathbf{f} \in \Ap(\Gamma,E) \;\longmapsto\; (\mathbf{f},y) \in \Ap(\overline{\Gamma},\overline{E})
    \]
    is called the \emph{canonical embedding} of \(\Ap(\Gamma,E)\) into \(\Ap(\overline{\Gamma},\overline{E})\). In particular, this identification allows us to regard \(\Ap(\Gamma,E)\) as a subset of \(\Ap(\overline{\Gamma},\overline{E})\).
\end{Definition}

The following lemma identifies a numerical condition (equality of cardinalities) equivalent to projective Cohen--Macaulayness, assuming the affine ring is already Cohen--Macaulay.

\begin{Lemma}
    \label{lem:AP_equal}
    Suppose that \(S(\Gamma)\) is arithmetically Cohen--Macaulay. Then the following are equivalent:
    \begin{enumerate}[a]
        \item \label{lem:AP_equal_a} \(\overline{S(\Gamma)}\) is arithmetically Cohen--Macaulay;
        \item \label{lem:AP_equal_b} \(\#\Ap(\Gamma,E)=\#\Ap(\overline{\Gamma},\overline{E})\).
    \end{enumerate} 
\end{Lemma}
\begin{proof}
    \begin{enumerate}[align=left, leftmargin=*]
        \item [\ref{lem:AP_equal_a} $\Rightarrow$ \ref{lem:AP_equal_b}:]
            Assume that $\overline{S(\Gamma)}$ is arithmetically
            Cohen--Macaulay and take arbitrary \(\bfc=(c_1,\dots,c_{e+1})\in
            \Ap(\overline{\Gamma},\overline{E})\).
            As $\bfc \in \overline{\Gamma}$, we necessarily have $\bfc^- \in
            \Gamma$.  Thus, there exists $\bff \in \Ap(\Gamma,E)$ such that
            $\bfc^- - \bff \in \sum_{i=e-(n-1)}^e \mathbb{N}\bfa_i$.
            By the
            canonical embedding, there exists $y \in \mathbb{N}$ with $(\bff,y)
            \in \Ap(\overline{\Gamma},\overline{E})$.
            Then $c_{e+1} \equiv -\lvert
            \bfc^- \rvert \equiv -\lvert \bff \rvert \equiv y \pmod{\delta}$.
            In other words, $\bfc - (\bff,y) \in \sum_{i=e-(n-1)}^{e+1}
            \mathbb{Z}\bfa_i^+$. Since \(\bfc,(\bff,y) \in
            \Ap(\overline{\Gamma},\overline{E})\) and $S[\overline{\Gamma}]$ is
            Cohen--Macaulay,  it follows from \Cref{cor:RG1998_1_6} that
            \(\bfc=(\bff,y)\). This implies that every element
            \(\Ap(\overline{\Gamma},\overline{E})\) is obtained via the
            canonical embedding of \(\Ap(\Gamma,E)\). In particular,
            \(\#\Ap(\Gamma,E)=\#\Ap(\overline{\Gamma},\overline{E})\).

        \item [\ref{lem:AP_equal_b} $\Rightarrow$ \ref{lem:AP_equal_a}:]
            Assume that $\#\Ap(\Gamma,E) = \#\Ap(\overline{\Gamma},
            \overline{E})$. 
            Hence, every element of \(\Ap(\overline{\Gamma},\overline{E})\) arises from the canonical embedding of \(\Ap(\Gamma,E)\).
            In particular, for every $\bfc \in
            \Ap(\overline{\Gamma},\overline{E})$, we have $\bfc^- \in
            \Ap(\Gamma,E)$.

            Suppose $\bfc, \bfd \in \Ap(\overline{\Gamma},\overline{E})$
            satisfy $\bfc - \bfd \in \sum_{i=e-(n-1)}^{e+1}
            \mathbb{Z}\bfa_i^+$.  Then
            \[
                \bfc^- - \bfd^- \in \sum_{i=e-(n-1)}^{e+1}
                \mathbb{Z}(\bfa_i^+)^- = \sum_{i=e-(n-1)}^e \mathbb{Z}\bfa_i.
            \]
            As $S(\Gamma)$ is arithmetically Cohen--Macaulay,
            \Cref{cor:RG1998_1_6} implies $\bfc^- = \bfd^-$.  Since both $\bfc$
            and $\bfd$ arise from the canonical embedding, we conclude $\bfc =
            \bfd$.  Applying \Cref{cor:RG1998_1_6} once more yields that
            $\overline{S(\Gamma)}$ is arithmetically Cohen--Macaulay.
            \qedhere
    \end{enumerate}
\end{proof}

We recall a result by Ojeda and Vigneron-Tenorio which shows that, under suitable Gr\"obner basis conditions, the Ap\'ery set \(\Ap(\Gamma,E)\) admits an explicit description. 

\begin{Theorem}
    [{\cite[Theorem 3.3]{Ojeda}}]
    \label{lem:describe_ap}
    Let \(\calG\) be a Gr\"obner basis of \(\frakp(\Gamma)\) with respect to some monomial order. Suppose that \(G(\ini(\frakp(\Gamma)))\subset \KK[x_1,\dots,x_{e-n}]\). Let \(\mathcal{A}=\calA(\Gamma)\) be the set of monomials in \(\KK[x_1,\dots,x_{e-n}]\) that are not divisible by any \(\operatorname{in}(g)\) for \(g\in \mathcal{G}\). Then, the following mapping \(\varphi\) is a bijection:
    \[
        \varphi: x_1^{k_1}\cdots x_{e-n}^{k_{e-n}}\in \calA \quad \mapsto \quad k_1\bfa_1+\cdots+k_{e-n}\bfa_{e-n} \in \Ap(\Gamma,E).
    \]
\end{Theorem}

Let \(\psi\) denote the map from \(\Mon(R)\) to \(\Gamma\) defined by sending the monomial \(x_1^{c_1}\cdots x_e^{c_e}\) to \(c_1\bfa_1+\cdots+c_e\bfa_e\).
It is clear that the map \(\varphi\) in \Cref{lem:describe_ap} is the restriction of \(\psi\) to \(\calA\).

To track how Ap\'ery elements relate to one another, we equip them with a natural partial order induced by the semigroup structure.
One can consider the order relation in $\Ap(\Gamma,E)$ given by
\[
    \bfc \leq_{\Gamma} \bfd \iff \bfd - \bfc \in \Gamma.
\]
The induced poset will be denoted by \(\Ap(\Gamma,E,\le_{\Gamma})\).
Similarly, we have the poset
\(\Ap(\overline{\Gamma},\overline{E},\le_{\overline{\Gamma}})\).  

We recall basic poset terminology needed for our comparisons.

\begin{Definition}
    Let $(P,\leq)$ be a finite poset.
    \begin{enumerate}[a]
        \item For $y,z \in P$, we say that $z$ \emph{covers} $y$, and denote it by $y \prec z$, if $y < z$ and there is no $w \in P$ such that $y < w < z$.
        \item We say that $P$ is \emph{graded} if there exists a function $\rho \colon P \to \mathbb{N}$, called a \emph{rank function}, such that $\rho(z) = \rho(y) + 1$ whenever $y \prec z$.
    \end{enumerate}
\end{Definition}

We can obtain more from the assumptions of \Cref{lem:describe_ap}.
\begin{Lemma}
    \label{lem:ap_graded}
    Let \(\calG\) be a Gr\"obner basis of \(\frakp(\Gamma)\) with respect to some monomial order. Suppose that \(G(\ini(\frakp(\Gamma)))\subset \KK[x_1,\dots,x_{e-n}]\). Furthermore, for every non-homogeneous element \(g\) in \(\calG\), the support of \(g\) contains at least one of the variables \(x_{e-(n-1)},\dots,x_e\). Then, the associated poset \(\Ap(\Gamma,E,\le_{\Gamma})\) is graded.
\end{Lemma}
\begin{proof}
    It follows from \Cref{lem:describe_ap} that
    \[
        \Ap(\Gamma,E)=\Set{\sum_{i=1}^{e-n}k_i\bfa_i|x_1^{k_1}\cdots
        x_{e-n}^{k_{e-n}}\in \calA(\Gamma)}.
    \]    
    We claim that the mapping \(\tau\), assigning \(\sum_{i=1}^{e-n}k_i\bfa_i\) with \(x_1^{k_1}\cdots x_{e-n}^{k_{e-n}}\in \calA(\Gamma)\) to \(\sum_{i=1}^{e-n}k_i\), is a well-defined rank function, which makes the poset \(\Ap(\Gamma,E,\le_{\Gamma})\) graded.
    \begin{enumerate}[i]
        \item First, since the map \(\varphi\) in \Cref{lem:describe_ap} is injective, the assignment \(\tau\) is well-defined.
        \item Second, suppose that \(\sum_{i=1}^{e-n}k_i'\bfa_i\le_{\Gamma}\sum_{i=1}^{e-n}k_i\bfa_i\) are two compatible elements with \(x_1^{k_1'}\cdots x_{e-n}^{k_{e-n}'}\) and \(x_1^{k_1}\cdots x_{e-n}^{k_{e-n}}\) in \(\calA\). Whence, we can write \(\sum_{i=1}^{e-n}k_i\bfa_i-\sum_{i=1}^{e-n}k_i'\bfa_i=\sum_{i=1}^{e-n}k_i''\bfa_i\) with \(x_1^{k_1''}\cdots x_{e-n}^{k_{e-n}''}\) in \(\calA\). It remains to show that \(\sum_{i=1}^{e-n}(k_i'+k_i''-k_i)=0\).

            If \(x_1^{k_1'+k_1''}\cdots x_{e-n}^{k_{e-n}'+k_{e-n}''}\in \calA\), it follows from the injectivity of \(\varphi\) that \(k_i=k_i'+k_i''\) for each \(i=1,\dots,e-n\). Whence, \(\sum_{i=1}^{e-n}(k_i'+k_i''-k_i)=0\).

            Otherwise,  \(x_1^{k_1'+k_1''}\cdots x_{e-n}^{k_{e-n}'+k_{e-n}''}\notin \calA\) and 
            \[
                h\coloneqq x_1^{k_1}\cdots x_{e-n}^{k_{e-n}}-x_1^{k_1'+k_1''}\cdots x_{e-n}^{k_{e-n}'+k_{e-n}''}
            \]
            is a nonzero binomial in \(\frakp\). Hence, \(x_1^{k_1}\cdots x_{e-n}^{k_{e-n}}\) and \(x_1^{k_1'+k_1''}\cdots x_{e-n}^{k_{e-n}'+k_{e-n}''}\) can be reduced by \(\calG\) to a common normal form. If \(h\) is not homogeneous, then one of the reduction process must involve some non-homogeneous element \(g\) in \(\calG\). By assumption on \(\calG\), the tail of \(g\) is divisible by some variable in \(\{x_{e-(n-1)},\dots,x_e\}\). Consequently, the common normal form does not belong to \(\KK[x_1,\dots,x_{e-n}]\). Since the Gr\"obner reduction process is invariant with respect to the map \(\psi\), this implies \(\sum_{i=1}^{e-n}k_i\bfa_i\notin \Ap(\Gamma,E)\), a contradiction. Therefore, \(h\) is homogeneous, which still means that \(\sum_{i=1}^{e-n}(k_i'+k_i''-k_i)=0\). \qedhere
    \end{enumerate} 
\end{proof}
The next proposition connects the combinatorics of the Ap\'ery posets to the projective Cohen--Macaulay property and to the Gr\"obner-basis condition used in \Cref{BettiSeqSurface}.
The minimality assumption on the generating sequence is made explicit in the following two results.

\begin{Proposition}
    \label{prop:Ap_iso}
    Let \(S(\Gamma)\) be arithmetically Cohen--Macaulay.
Assume also that $\underline{\bfa}=\{\bfa_1,\dots,\bfa_e\}$ generates $\Gamma$ minimally.
Then the following
    conditions are equivalent:
    \begin{enumerate}[a]
        \item \label{prop:Ap_iso_a} The posets
            \(\Ap(\overline{\Gamma},\overline{E},\le_{\overline{\Gamma}})\) and
            \(\Ap(\Gamma, E,\le_{\Gamma})\) are isomorphic via the canonical
            embedding;
        \item \label{prop:Ap_iso_b} The closure \(\overline{S(\Gamma)}\) is
            arithmetically Cohen--Macaulay, and the associated poset
            \(\Ap(\Gamma, E,\le_{\Gamma})\) is graded;
        \item \label{prop:Ap_iso_c} The closure \(\overline{S(\Gamma)}\) is
            arithmetically Cohen--Macaulay.
            Moreover, with respect to the degree reverse
            lexicographic order $<$ of \Cref{CMEQ_new}, the support of every
            non-homogeneous element of the reduced Gr\"obner basis of
            \(\mathfrak{p}\) contains at least one of the variables
            \(x_{e-(n-1)},\dots,x_e\).
    \end{enumerate}
\end{Proposition}
\begin{proof}
    Let \(\calG\) be a reduced Gr\"obner basis of the defining ideal \(\frakp\)
    of \(\Gamma\) as in the assumptions of \Cref{CMEQ_new}.
    \begin{enumerate}[align=left, leftmargin=*]
        \item [\ref{prop:Ap_iso_a} $\Rightarrow$ \ref{prop:Ap_iso_b}:]
            If \(\Ap(\overline{\Gamma},\overline{E},\le_{\overline{\Gamma}})\)
            and \(\Ap(\Gamma, E,\le_{\Gamma})\) are isomorphic, then these two
            posets have the same number of elements. As a result,
            $\overline{S(\Gamma)}$ is arithmetically Cohen--Macaulay by
            \Cref{lem:AP_equal}.  Moreover, since
            \(\Ap(\overline{\Gamma},\overline{E},\le_{\overline{\Gamma}})\) is
            graded,  \(\Ap(\Gamma, E,\le_{\Gamma})\) is also graded. 

        \item [\ref{prop:Ap_iso_b} $\Rightarrow$ \ref{prop:Ap_iso_c}:]
            Let \(g\in \calG\) be a non-homogeneous element. Since
            \(\overline{S(\Gamma)}\) is Cohen--Macaulay, it follows from
            \Cref{CMEQ_new} that none of the variable in
            \(\calE\coloneqq\{x_{e-(n-1)},\dots,x_{e}\}\) divides the initial
            monomial \(\ini(g)\) of \(g\). It suffices to show that some
            variable in \(\calE\) divides the tailing monomial \(\tail(g)\) of
            \(g\). Suppose for contradiction that this is not true. Then
            \(\ini(g),\tail(g)\in \KK[x_1,\dots,x_{e-n}]\). Let \(\psi\) be the
            map from \(\Mon(R)\) to \(\Gamma\), sending \(x_1^{c_1}\cdots
            x_e^{c_e}\) to \(c_1\bfa_1+\cdots+c_e\bfa_e\). Whence,
            \(\psi(\ini(g))=\psi(\tail(g))\). Suppose that
            \(\ini(g)=\bfx^{\bfalpha}\) and \(\tail(g)=\bfx^{\bfbeta}\). We
            have two cases.
            \begin{enumerate}[i]
                \item Suppose that \(\psi(\ini(g))\in \Ap(\Gamma,E)\). Since
                    \(\abs{\bfalpha}>\abs{\bfbeta}\), there are two saturated
                    chains of different lengths from \(\mathbf{0}\) to
                    \(\psi(\ini(g))\) in the poset
                    \(\Ap(\Gamma,E,\le_{\Gamma})\). This is against the
                    assumption that \(\Ap(\Gamma,E,\le_{\Gamma})\) is graded.

                \item Suppose that \(\psi(\ini(g))\notin \Ap(\Gamma,E)\).
                    Since \(\psi(\ini(g))\in\Gamma\), there exists a monomial \(\bfm\in
                    \psi^{-1}(\psi(\ini(g)))\) whose support intersects
                    \(\calE\). Let \(\bfm\) be the least monomial with respect
                    to the monomial order in \(\psi^{-1}(\psi(\ini(g)))\), such
                    that this is the case.  Set \(g'\coloneqq \bfm-\tail(g)\).
                    Notice that none of the variable in \(\calE\) divides
                    \(\tail(g)\). Therefore, \(g'\) is nonzero. Furthermore,
                    since \(\calG\) is a reduced Gr\"obner basis, \(\tail(g)\)
                    is the least monomial in \(\psi^{-1}(\psi(\ini(g)))\).
                    Therefore, \(\ini(g')=\bfm\). Since the support of \(\bfm\)
                    intersects \(\calE\), it follows from \Cref{CMEQ_new} that
                    \(g'\) does not belong to \(\calG\). Therefore, there
                    exists another \(h\in \calG\) such that \(\ini(h)\) divides
                    \(\bfm\) strictly. Notice that \(\bfm'\coloneqq \bfm
                    \tail(h)/\ini(h)\in (\psi^{-1}(\psi(\ini(g)))\) and
                    \(\bfm'<\bfm\) with respect to the monomial order. Since
                    the support of \(\ini(h)\) does not intersect \(\calE\),
                    the support of \(\bfm'\) intersects \(\calE\), which
                    contradicts the choice of \(\bfm\). 
            \end{enumerate} 

        \item [\ref{prop:Ap_iso_c} $\Rightarrow$ \ref{prop:Ap_iso_a}:]
                Since \(\overline{S(\Gamma)}\) is arithmetically Cohen--Macaulay,
                for each \(g\in \calG\), the support of \(\ini(g)\) does not
                intersect \(\calE\) by \Cref{CMEQ_new}. Furthermore, if \(g\) is
                non-homogeneous, the support of \(\tail(g)\) must intersect
                \(\calE\) by the assumption of \ref{prop:Ap_iso_c}.  
                It follows from \Cref{lem:describe_ap} that
                \[
                    \Ap(\Gamma,E)=\Set{\sum_{i=1}^{e-n}k_i\bfa_i|x_1^{k_1}\cdots
                    x_{e-n}^{k_{e-n}}\in \calA(\Gamma)}.
                \]    
                Furthermore, it follows from \Cref{lem:ap_graded} that the associated poset \(\Ap(\Gamma,E,\le_{\Gamma})\) is graded.

                Since \(\calG^h=\{g^h\mid g\in \calG\}\) is a reduced Gr\"obner basis of \(\overline{\frakp(\Gamma)}\), it follows from \Cref{lem:describe_ap} that
                \begin{equation*}
                    \label{AperySetSum}
                    \Ap(\overline{\Gamma},\overline{E})= \Set{\sum_{i=1}^{e-n}
                    k_i\bfa_i^+|x_1^{k_1}\cdots x_{e-n}^{k_{e-n}}\in \calA(\overline{\Gamma})}.
                \end{equation*}
                Since \(\calA(\Gamma)=\calA(\overline{\Gamma})\), we can simply write it as \(\calA\).

            Suppose that \(\sum_{i=1}^{e-n}\alpha_i\bfa_i\),
            \(\sum_{i=1}^{e-n}\beta_i\bfa_i\), and
            \(\sum_{i=1}^{e-n}\gamma_i\bfa_i\) are three elements in
            \(\Ap(\Gamma,E)\) with \(x_1^{\alpha_1}\cdots
            x_{e-n}^{\alpha_{e-n}}\), \(x_1^{\beta_1}\cdots
            x_{e-n}^{\beta_{e-n}}\), and \(x_1^{\gamma_1}\cdots
            x_{e-n}^{\gamma_{e-n}}\) in \(\calA\), such that
            \[\sum_{i=1}^{e-n}\alpha_i\bfa_i
            +\sum_{i=1}^{e-n}\beta_i\bfa_i=\sum_{i=1}^{e-n}\gamma_i\bfa_i.\]
            As a result, \(\sum_{i=1}^{e-n}\alpha_i\abs{\bfa_i} +
            \sum_{i=1}^{e-n}\beta_i\abs{\bfa_i}
            =\sum_{i=1}^{e-n}\gamma_i\abs{\bfa_i}\).  Furthermore, it follows
            from the grading condition that \(\sum_{i=1}^{e-n}\alpha_i
            +\sum_{i=1}^{e-n}\beta_i=\sum_{i=1}^{e-n}\gamma_i\). Therefore, we
            can infer that \(\sum_{i=1}^{e-n}\alpha_i\bfa_i^+
            +\sum_{i=1}^{e-n}\beta_i\bfa_i^+=\sum_{i=1}^{e-n}\gamma_i\bfa_i^+\).
            This implies that \(\Ap(\Gamma, E,\le_{\Gamma})\) is a subposet of
            \(\Ap(\overline{\Gamma},\overline{E},\le_{\overline{\Gamma}})\).
            Since they have same cardinality by \Cref{lem:AP_equal}, they are
            indeed isomorphic.  \qedhere
    \end{enumerate} 
\end{proof}

Combining the algebraic and combinatorial viewpoints, we now show that an isomorphism of Ap\'ery posets forces equality of affine and projective Betti sequences.

\begin{Theorem}\label{ApIso}
    \emergencystretch=3em
Assume that $\underline{\bfa}=\{\bfa_1,\dots,\bfa_e\}$ generates $\Gamma$ minimally. If \(S(\Gamma)\) is arithmetically Cohen--Macaulay and the associated posets
$\Ap(\overline{\Gamma},\overline{E},\le_{\overline{\Gamma}})$ and $\Ap(\Gamma,E,\le_{\Gamma})$ are isomorphic, then  
    \[
        \beta_i^R(S(\Gamma)) = \beta_i^{\overline{R}}(\overline{S(\Gamma)})
    \]
    for all \(i\).
\end{Theorem}

\begin{proof}
    The conclusion follows from \Cref{BettiSeqSurface} and \Cref{prop:Ap_iso}.
\end{proof}

The converse does not hold in general: equal Betti sequences need not imply an isomorphism of Ap\'ery posets, as the next example demonstrates.

\begin{Example}\label{Example:NotISO}
    We consider the semigroup $\Gamma$ generated by the elements $\bfa_1=(1,2),
    \bfa_2=(0,3), \bfa_3=(3,3), \bfa_4=(2,3), \bfa_5=(0,6), \bfa_6=(6,0)$.  The
    semigroup rings $S(\Gamma)$ and $S(\overline{\Gamma})$ have the same Betti
    sequence $(1,4,6,4,1)$.  However, the posets
    $\Ap(\overline{\Gamma},\overline{E},\le_{\overline{\Gamma}})$ and
    $\Ap(\Gamma,E,\le_{\Gamma})$ are not isomorphic even though they have the
    same cardinality. One can see this by looking at the incompatible pair $(3,6,3),(2,4,6)\in \Ap(\overline{\Gamma},\overline{E},\le_{\overline{\Gamma}})$. Notice that $(3,6)$ covers $(2,4)$ in $\Ap(\Gamma,E,\le_{\Gamma})$.

\end{Example}

\section{Gorensteinness}

    Let $\overline{\Gamma}$ be a projective semigroup whose minimal generators are \((n+1)\)-tuples of the same degree \(\delta\). Assume that the cone generated by $\overline{\Gamma}$ is simplicial.
The goal of this section is to characterize the
Gorensteinness of \(S(\overline{\Gamma})\) in terms of the Gorensteinness of
the affine charts of \(S(\overline{\Gamma})\). For later use, we introduce a convenient ``hat'' notation to
denote the deletion of coordinates and the projection of semigroups.
Given a tuple $\mathbf{x} = (x_1,\dots,x_{n+1})$, let
\[
    \widehat{\mathbf{x}}_i = (x_1,\dots,x_{i-1},x_{i+1},\dots,x_{n+1})
\]
be the tuple obtained from $\mathbf{x}$ by removing the $i$-th component.  If
$\overline{\Gamma}$ is the given projective semigroup, we set
$\widehat{\overline{\Gamma}}_i = \{\widehat{\mathbf{x}}_i \mid \mathbf{x} \in
\overline{\Gamma}\}$. 
Furthermore, if $\overline{\Gamma}$ is simplicial with
respect to the extremal set $\overline{E}$, we define $\widehat{\overline{E}}_i =
\{\widehat{\mathbf{x}}_i \mid \mathbf{x} \in \overline{E}\} \setminus
\{\mathbf{0}\}$.

The next lemma provides a combinatorial lifting criterion: if two distinct
coordinate deletions yield Ap\'ery elements and the total degree is compatible
with \(\delta\), then the original vector is itself an Ap\'ery element in the
projective semigroup.

\begin{Lemma}
    \label{lem:comb_ap_elements}
    Assume that \(S(\overline{\Gamma})\) is arithmetically Cohen--Macaulay. If \(\bfx\in \NN^{n+1}\) satisfies \(\abs{\bfx}\equiv 0\pmod \delta\), and there exist \(1\le i\ne j\le n+1\) such that \(\widehat{\bfx}_i\in \Ap(\widehat{\overline{\Gamma}}_i,\widehat{\overline{E}}_i)\) and \(\widehat{\bfx}_j\in \Ap(\widehat{\overline{\Gamma}}_j,\widehat{\overline{E}}_j)\), then \(\bfx\in \Ap(\overline{\Gamma},\overline{E})\).
\end{Lemma}
\begin{proof}
    Suppose that \(\bfx=(x_1,\dots,x_{n+1})\).  It follows from the canonical
    embedding of
    \(\Ap(\widehat{\overline{\Gamma}}_i,\widehat{\overline{E}}_i)\)
    that there exists \(b_i\in \NN\) such that 
    \[
        \bfc_i\coloneqq (x_1,\dots,x_{i-1},b_i,x_{i+1},\dots,x_{n+1})\in
        \Ap(\overline{\Gamma},\overline{E}).
    \] 
    Since \(\abs{\bfx}\equiv \abs{\bfc_i}\equiv 0\pmod \delta\), \(b_i\equiv
    x_i\pmod \delta\). We can similarly define $\bfc_j$ and $b_j$, and obtain
    $b_j\equiv x_j\pmod \delta$.  Notice that $\bfc_i-\bfc_j\in
    \sum_{k=e-(n-1)}^e\ZZ\bfa_k$. It follows from \Cref{cor:RG1998_1_6} and the
    Cohen--Macaulay assumption on $\overline{\Gamma}$ that $\bfc_i=\bfc_j$. In
    particular, $b_i=x_i$. This implies that $\bfx=\bfc_i\in
    \Ap(\overline{\Gamma},\overline{E})$.
\end{proof}

We now give a characterization of when the projective semigroup ring is arithmetically Gorenstein in terms of the Ap\'ery posets of its coordinate projections and a simple congruence condition.

\begin{Theorem}
    \label{thm:Gor}
    Let \(\overline{\Gamma}\) be a projective simplicial semigroup of \((n+1)\)-tuples with respect to the extremal set \(\overline{E}\) of tuples of degree \(\delta\). Let $\bfM=(M_1,\dots,M_{n+1})$ be the tuple defined by $M_i\coloneqq \max\{c_i\mid \bfc=(c_1,\dots,c_{n+1})\in\Ap(\overline{\Gamma},\overline{E})\}$.
    Then, the following conditions are equivalent:
    \begin{enumerate}[a]
        \item \label{thm:Gor_a}\(S(\overline{\Gamma})\) is arithmetically Gorenstein;
        \item \label{thm:Gor_b}\(S(\overline{\Gamma})\) is arithmetically
            Cohen--Macaulay, $|\bfM|=M_1+\cdots+M_{n+1} \equiv 0 \pmod \delta$,
            and \(S(\widehat{\overline{\Gamma}}_i)\) is arithmetically Gorenstein for
            \(i=1,\dots,n+1\).
    \end{enumerate} 
\end{Theorem}
\begin{proof}
    \begin{enumerate}[align=left,leftmargin=*]
        \item [\ref{thm:Gor_a} \(\Rightarrow\) \ref{thm:Gor_b}:]
            Since \(S(\overline{\Gamma})\) is arithmetically Gorenstein, the
            Cohen--Macaulayness is immediate.

            Since \(\overline{\Gamma}\) is simplicial, by \cite[Theorem
            4.6]{RG1998}, the Gorensteinness amounts to saying that the poset
            \(\Ap(\overline{\Gamma},\overline{E},\le_{\overline{\Gamma}})\) has
            a unique maximal element, which must be \(\bfM\). Since \(\bfM\in
            \overline{\Gamma}\), \(\abs{\bfM}\equiv 0\pmod \delta\). 

            Furthermore, for each \(i=1,\dots,n+1\), it follows from
            \Cref{lem:AP_equal} that \(\widehat{\bfM}_i\) is the unique maximal
            element of the poset
            \(\Ap(\widehat{\overline{\Gamma}}_i,\widehat{\overline{E}}_i,
            \le_{\widehat{\overline{\Gamma}}_i})\).  Since
            \(\widehat{\overline{\Gamma}}_i\) is still simplicial with respect to the
            extremal set \(\widehat{\overline{E}}_i\), and is Cohen--Macaulay
            by \Cref{cor:projCM_implies_localCM}, by \cite[Theorem
            4.8]{RG1998}, \(\widehat{\overline{\Gamma}}_i\) is Gorenstein.

        \item [\ref{thm:Gor_b} \(\Rightarrow\) \ref{thm:Gor_a}:]
            For each \(i=1,\dots,n+1\), the semigroup \(\widehat{\overline{\Gamma}}_i\) is
            still simplicial.  Since \(S(\widehat{\overline{\Gamma}}_i)\) is
            arithmetically Gorenstein, from \cite[Theorem 4.6]{RG1998}, this
            amounts to saying the poset \(\Ap(\widehat{\overline{\Gamma}}_i,
            \widehat{\overline{E}}_i, \le_{\widehat{\overline{\Gamma}}_i})\)
            has a unique maximal element, which of course is
            \(\widehat{\bfM}_i\).

            As we implicitly assume that \(n\ge 2\), we can take \(1\le i\ne
            j\le n+1\). Since \(\widehat{\bfM}_i\in
            \Ap(\widehat{\overline{\Gamma}}_i, \widehat{\overline{E}}_i)\)  and
            \(\widehat{\bfM}_j\in \Ap(\widehat{\overline{\Gamma}}_j,
            \widehat{\overline{E}}_j)\), and \(\abs{\bfM}\equiv 0\pmod
            \delta\), it follows from \Cref{lem:comb_ap_elements} that
            \(\bfM\in \Ap(\overline{\Gamma},\overline{E})\). Of course,
            \(\bfM\) is the componentwise largest element of
            \(\Ap(\overline{\Gamma}, \overline{E})\).  From \cite[Theorem
            4.8]{RG1998}, it remains to show that it is the unique maximal
            element in the associated poset \(\Ap(\overline{\Gamma},
            \overline{E},\le_{\overline{\Gamma}})\).

            To see this, take arbitrary element \(\bfM'=(M_1',\dots,M_{n+1}')\in \Ap(\overline{\Gamma}, \overline{E})\), hence \( \abs {\bfM'} \equiv 0 \pmod \delta\). 
            Set \(\bfM''\coloneqq \bfM-\bfM'\). Naturally, \(\bfM''\in\NN^{n+1}\).
            Since \(\widehat{\bfM'}_i \le \widehat{\bfM}_i\) in the poset \(\Ap(\widehat{\overline{\Gamma}}_i, \widehat{\overline{E}}_i, \le_{\widehat{\overline{\Gamma}}_i})\), this implies that \(\widehat{\bfM''}_i\in \Ap(\widehat{\overline{\Gamma}}_i, \widehat{\overline{E}}_i)\).  Similarly, \(\widehat{\bfM''}_j\in \Ap(\widehat{\overline{\Gamma}}_j, \widehat{\overline{E}}_j)\).  Furthermore, since \(\abs {\bfM} \equiv  \abs {\bfM'} \equiv  0 \pmod \delta\), we have  \(\abs {\bfM''}\equiv 0\pmod \delta\). Therefore, it follows from \Cref{lem:comb_ap_elements} that \(\bfM''\in \Ap(\overline{\Gamma},\overline{E})\). This shows that \(\bfM\) is the unique maximal element of the poset \(\Ap(\overline{\Gamma}, \overline{E},\le_{\overline{\Gamma}})\).
            \qedhere
    \end{enumerate} 
\end{proof}

We conclude with an example illustrating the Gorenstein criterion above and the
role played by the congruence condition on \(|\bfM|\).

\begin{Example}\label{ExampleGor}
    The semigroup $\overline{\Gamma}$ generated by the \(2\)-tuples $\bfa_1=(3,
    3)$, $\bfa_2=(2, 4)$, $\bfa_3=(4, 2)$, $\bfa_4=(0, 6)$, $\bfa_5=(6, 0)$ is
    Cohen--Macaulay, but not Gorenstein.  Indeed, we have 
    \[
        \Ap(\overline{\Gamma},\overline{E})=
        \{
            (0, 0), (3, 3), (2, 4), (4, 2), (5, 7), (7, 5)
        \},
    \]
    with two maximal elements in the associated poset.  On the other hand,
    $\widehat{\overline{\Gamma}}_1=\widehat{\overline{\Gamma}}_2$, minimally
    generated by $2$ and $3$, is Gorenstein. Notice that $\delta=6$ and the
    biggest element in the
    $\Ap(\widehat{\overline{\Gamma}}_1,\delta)=\{0,2,3,4,5,7\}$ is $7$. But
    $7+7\not\equiv 0\pmod 6$.
\end{Example}

\begin{acknowledgment*}
    The first author was partially supported by the AMS-Simons Research
    Enhancement Grants for Primarily Undergraduate Institution Faculty 2024.
    The second author acknowledges partial support from the ``the Fundamental
    Research Funds for Central Universities'' and ``Quantum Science and
    Technology - National Science and Technology Major Project''
    (2021ZD0302902).
\end{acknowledgment*}

\noindent
\textbf{Data availability} Data sharing is not applicable to this article as no datasets were generated or analyzed
during the current study.

\medskip

\noindent\textbf{Declaration of generative AI and AI-assisted technologies in the writing process:}
During the preparation of this work the authors used ChatGPT in order to improve readability and language of the work. After using this tool, the authors reviewed and edited the content as needed and take full responsibility for the content of the publication.

\bibliographystyle{amsplain}
\bibliography{Betti}
\end{document}